\documentclass[12pt,reqno]{amsart}
\usepackage{amsthm,amsmath,amssymb}
\usepackage{graphicx}
\usepackage{float}
\usepackage[colorlinks=true,
linkcolor=blue,
urlcolor=blue,
citecolor=blue]{hyperref}
\usepackage[T1]{fontenc}
\usepackage{mathtools}
\usepackage{relsize}
\usepackage{ytableau}
\usepackage{tikz}
\usepackage{enumerate}
\usepackage[toc,page]{appendix}
\usepackage{lscape}
\usepackage{multirow}
\usepackage{adjustbox,expl3,etoolbox} 
\usepackage[margin = 3cm]{geometry}
\usepackage{diagbox}
\usepackage{xcolor}
\usepackage{longtable}
\usepackage{comment}
\usepackage{amsaddr}
\usepackage{stmaryrd}
\usepackage[backend=biber, giveninits=true, style=alphabetic, sorting=nyt]{biblatex}
\usepackage{tabularx}
\usepackage{booktabs}

\newtheorem{thm}{Theorem}[section]

\newtheorem{prop}[thm]{Proposition}
\newtheorem{clem}[thm]{Computational Lemma}
\theoremstyle{definition}

\newtheorem{conj}[thm]{Conjecture}
\newtheorem{cor}[thm]{Corollary}

\newtheorem{rmk}[thm]{Remark}

\newtheorem{qst}[thm]{Question}

\DeclareMathOperator\Aut{Aut}

\newcommand\sym[1]{\operatorname{Sym}(#1)}
\newcommand{\alt}[1]{\operatorname{Alt}(#1)}
\newcommand{\agl}[2]{\operatorname{AGL}_#1(#2)}

\newcommand{\psl}[2]{\operatorname{PSL}_#1(#2)}

\newcommand{\sln}[2]{\operatorname{SL}_{#1}(#2)}
\newcommand{\pg}[2]{\operatorname{PG}_{#1}(#2)}

\newcommand{\itbf}[1]{{\bf{{\emph{{#1}}}}}}

\usepackage[indentafter]{titlesec}
\titleformat{name=\section}{}{\thetitle.}{0.4em}{\centering\bfseries}
\titleformat{name=\subsection}[runin]{}{\thetitle.}{0.5em}{\bfseries}[.]
\titleformat{name=\subsubsection}[runin]{}{\thetitle.}{0.5em}{\itshape}[.]
\titleformat{name=\paragraph,numberless}[runin]{}{}{0em}{}[.]
\titlespacing{\paragraph}{0em}{0em}{0.5em}
\titleformat{name=\subparagraph,numberless}[runin]{}{}{0em}{}[.]
\titlespacing{\subparagraph}{0em}{0em}{0.5em}

\title[non-diagonalizable vertex-primitive arc-transitive digraphs]{An infinite family of non-diagonalizable vertex-primitive arc-transitive digraphs}

\author[A.S. Razafimahatratra]{Andriaherimanana Sarobidy Razafimahatratra}
\address{Department of Mathematics and Computer Science, University of Lethbridge,\\
	4401 University Drive West, Lethbridge, AB T1K 3M4, Canada}
\email{\href{mailto:sarobidy@phystech.edu}{sarobidy@phystech.edu}}



\date{\today}

\begin{document}

	\maketitle
	
	
	\begin{abstract}
		In [{\it Combinatorica} {\bf 44}, No. 1, 179-203 (2024)], Li, Xia, Zhou, and Zhu conjectured that every vertex-primitive arc-transitive digraph is diagonalizable. In this paper, we disprove this conjecture by constructing an infinite family of vertex-primitive arc-transitive digraphs that are not diagonalizable.
	\end{abstract}
	
	
	\section{Introduction}
	
	A digraph is a pair $X = (\Omega,\to)$, where $\Omega$ is a finite set and $\to$ is a relation on $\Omega$ that is not reflective. For any vertices $\alpha,\beta\in \Omega$, we will write $\alpha\to \beta$ to mean that $(\alpha,\beta) \in \to$. The \itbf{adjacency matrix} of $X$ is the matrix $A_X$ indexed by $\Omega$ in its rows and columns, and with the property that $A_X(\alpha,\beta) = 1$ if $\alpha \to \beta$, and $0$ otherwise. Recall that a matrix $A$ is diagonalizable over $\mathbb{C}$ if there exists an invertible matrix $P\in \operatorname{Mat}_\Omega(\mathbb{C})$ and a diagonal matrix $D \in \operatorname{Mat}_\Omega(\mathbb{C})$ such that $AP = PD$. The digraph $X$ is called \itbf{diagonalizable} if $A_X$ is diagonalizable, otherwise it is called non-diagonalizable. If $A_X$ is symmetric or equivalently if $\to$ is symmetric, then $X$ is obviously diagonalizable. If $A_X$ is not symmetric however, then $X$ need not be diagonalizable. For instance, a directed path on $n$ vertices has adjacency matrix equal to an $n\times n$ nilpotent Jordan block, which is therefore not diagonalizable. This paper focuses on non-diagonalizable digraphs that are highly symmetric.
	
	Recall that a transitive permutation group $G\leqslant\sym{\Omega}$ is \itbf{primitive} if the only $G$-invariant partitions of $\Omega$ are $\{\{\omega\}: \omega\in \Omega\}$ and $\{\Omega\}$. We call these two partitions of $\Omega$ trivial. If there are other $G$-invariant partitions of $\Omega$ except for the trivial ones, then $G\leqslant\sym{\Omega}$ is called \itbf{imprimitive}.
	Given a digraph $X = (\Omega,\to)$, we denote by $\Aut(X)$ the automorphism group of $X$. If $\Aut(X)$ is transitive, then we say that $X$ is a vertex-transitive digraph. If $\Aut(X)$ is a primitive group, then the digraph $X$ is called a \itbf{vertex-primitive digraph}. A digraph $X=(\Omega,\to)$ is called \itbf{arc transitive} if $\Aut(X)$ acts transitively on $\to$. Given a finite group $G$ and a subset $C\subset G\setminus \{1\}$, a \itbf{Cayley digraph} of $G$ with connection set $C$ is a digraph denoted by $\operatorname{Cay}(G,C)$ with vertex set $G$, and $g\to h$ if $hg^{-1} \in C$.
	
	As in the case of directed paths, non-diagonalizable digraphs can be easily constructed using non-diagonalizable matrices with entry $0$ or $1$, whose diagonal entries are $0$. Indeed, every $01$-matrix with diagonal entries consisting of zeros is the adjacency matrix of a digraph, so such a construction always yields a non-diagonalizable digraph. However, as one would expect, digraphs obtained from such constructions are not regular and not symmetric most of the time. Therefore, it is of interests to construct highly regular or highly symmetric non-diagonalizable digraphs. In \cite{Cameron}, Cameron asked whether every arc-transitive digraph is diagonalizable. In \cite{godsil1982eigenvalues}, Godsil showed using digraph covers that non-diagonalizable vertex-transitive digraphs exist. In \cite{Babai1985}, Babai extended Godsil's results and gave a negative answer to Cameron's question. In particular, Babai showed that the minimal polynomial of any $n\times n$ integral matrix divides the minimal polynomial of some arc-transitive digraph on $n$ vertices. In the same paper \cite{Babai1985}, Babai also asked whether non-diagonalizable $s$-arc-transitive digraphs for $s\geq 2$ and non-diagonalizable vertex-primitive digraphs exist. These two questions were recently answered in \cite{zbMATH07829397} by Li, Xia, Zhou, and Zhu by finding small Cayley digraphs with the desired properties. The smallest non-diagonalizable vertex-primitive digraphs was determined by the author in \cite{razafimahatratra2024note} using the theory of association schemes, and it was shown that such digraphs arise from the action of $\psl{2}{17}$ on $2$-subsets of  the projective line $\pg{1}{17}$. Based on computational evidence on digraphs with number of vertices up to 1000, Li et al. in turn conjectured the following in \cite{zbMATH07829397}.
	
	\begin{conj}[{\cite[Conjecture~2.1]{zbMATH07829397}}]
		Every vertex-primitive arc-transitive digraph is diagonalizable.\label{conj}
	\end{conj}
	
	In this paper, we disprove this conjecture by giving an infinite family of vertex-primitive arc-transitive digraphs. In Section~\ref{sect:family}, we first construct a family of digraphs $(\Gamma_q)_q$, where $q$ is the power of an odd prime, consisting of vertex-primitive and arc-transitive digraphs $\Gamma_q$, which are Cayley digraphs on the group $\psl{2}{q}\times \psl{2}{q}$. We show, in Proposition~\ref{prop:inverse-closed}, that the digraph $\Gamma_q$ is a symmetric digraph if and only if $q\equiv 1 \pmod4$. In other words, $\Gamma_q$ is diagonalizable whenever $q\equiv 1 \pmod 4$. When $q\equiv 3\pmod 4$, parts of the family of digraphs $(\Gamma_q)_q$ are counterexamples to Conjecture~\ref{conj}. We state our main result in the next theorem.
	
	\begin{thm}
		Let $G_q = \psl{2}{q}$. For any power $q$ of an odd prime such that $q\equiv 3\pmod 4$ and $7\leqslant q\leqslant 100$, there exists a subset $C_q \subset G_q\times G_q$ not containing the identity element of $G_q\times G_q$ such that the graph $\Gamma = \operatorname{Cay}(G_q\times G_q,C_q)$ is a non-diagonalizable vertex-primitive arc-transitive digraph.\label{thm:main}
	\end{thm}
	
	We use a digraph product to produce an infinite family from the digraphs in Theorem~\ref{thm:main}.
	Given two digraphs $X = (V(X), \to_X )$ and $Y = (V(Y),\to_Y)$, the \itbf{direct product} of $X$ and $Y$ is the graph $X \times Y$ whose vertex set is $V(X) \times V(Y)$, and $(u,v)\to (s,t)$ if $u\to_X s$ and $v\to_Y t$. We denote by $\Gamma^n_q$ the direct product $\Gamma_q \times \Gamma_q \times \ldots \times \Gamma_q$ of $n$ copies of $\Gamma_q$. By \cite[Lemma~2.6]{zbMATH07829397}, the digraph $\Gamma^n_q$ is non-diagonalizable, whenever $\Gamma_q$ is non-diagonalizable. Therefore, we also obtain the following corollary to Theorem~\ref{thm:main}
	\begin{cor}
		There are infinitely many vertex-primitive arc-transitive digraphs that are not diagonalizable. In particular, $\{\Gamma_q^n: n\in \mathbb{N} \}$ is an infinite family of such digraphs, for any power $7\leqslant q\leqslant 100$ of an odd prime with $q\equiv 3\pmod 4$.\label{cor:main}
	\end{cor}
	
	\section{A family of Cayley digraphs}\label{sect:family}
	Throughout this section, we let $q$ be the power of an odd prime. Recall that $\sln{2}{q}$ is the group of all $2\times 2$ matrices with determinant equal to $1$, and $\psl{2}{q} = \sln{2}{q}/Z(\sln{2}{q}) = \sln{2}{q}/\{\pm I\}$, where $I$ is the identity matrix. We shall use the notation $G_q:= \psl{2}{q}$. In addition, we will also use matrices of $\sln{2}{q}$ to represent the elements $G_{q}$. We consider the element of $G_{q}$ given by 
	\begin{align*}
		h = 
		\begin{bmatrix}
			1 & 1\\
			0 & 1
		\end{bmatrix}.
	\end{align*}
	It is clear that the order of $h$ in $G_q$ is $p$; the size of the prime field of $\mathbb{F}_q$.
	
	The group $G_q$ acts by componentwise conjugation on itself. Define the map $\gamma_x \in \sym{G_q\times G_q}$ such that $(g,h)^{\gamma_x} = (xgx^{-1},xhx^{-1})$ for $g,h,x\in G_q$. In addition, define the group 
	\begin{align*}
		K_q = \left\{ \gamma_x: x \in G_q \right\}\cong G_q.
	\end{align*} We denote by $O_q$ the $K_q$-orbit of $(h,h^{-1})$ in this action by componentwise conjugation. It is immediate that the stabilizer of $(h,h^{-1})$ is $\operatorname{C}_{G_q}(\langle h\rangle)$, which is the Sylow $p$-subgroup of $G_q$ consisting of all upper triangular matrices with diagonal entries equal to $1$. Therefore, by the orbit-stabilizer lemma, we have 
	\begin{align*}
		|O_q|=|(h,h^{-1})^{K_q}| = \frac{|K_q|}{|\operatorname{C}_{G_q}(\langle h\rangle)|} = \frac{q^2-1}{2}.
	\end{align*}

	Now, we define the map $\psi \in \sym{G_q\times G_q}$ such that $(g,h)^\psi = (h^{-1},h^{-1}g)$ for any $g,h\in G_q$. For $g,h\in G_q$, we have $(g,h)^{\psi^2} = (h^{-1},h^{-1}g)^\psi = (g^{-1}h,g^{-1}hh^{-1}) = (g^{-1}h,g^{-1})$, and $(g,h)^{\psi^3} = (g^{-1}h,g^{-1})^{\psi} = (g,gg^{-1}h) = (g,h)$. Therefore, $\psi$ has order $3$. Using this, we define
	\begin{align*}
		C_q = O_q \cup O_q^\psi \cup O_q^{\psi^2} \subseteq G_q\times G_q.
	\end{align*}
	Another useful expression of $C_q$ is 
	\begin{align*}
		C_q = \left\{ (x,x^{-1}),(x,x^2),(x^{-2},x^{-1}) : x\in \psl{2}{q} \mbox{ is conjugate to $h$} \right\}.
	\end{align*}
	
	Note that for any $x\in G_q$ and $(g,h)\in G_q\times G_q$, we have 
	\begin{align*}
		(g,h)^{\psi^{-1}\gamma_x \psi} &=(g^{-1}h,g^{-1})^{\gamma_x \psi }\\ 
		&=  (xg^{-1}hx^{-1},xg^{-1}x^{-1})^{\psi}\\
		&= (xgx^{-1},(xgx^{-1})(xg^{-1}hx^{-1}))\\
		&= (xgx^{-1},xhx^{-1})\\
		&=(g,h)^{\gamma_x}.
	\end{align*}
	Therefore, $\gamma_x$ and $\psi$ commute for any $x\in G_q$, and thus $\langle K_q,\psi \rangle = K_q\times \langle \psi\rangle$.
	
	\begin{prop}
		For any $q = p^k$ where $p$ is an odd prime, we have
		\begin{align*}
			|C_q| = 
			\begin{cases}
				\frac{3(q^2-1)}{2} &\mbox{ if }p\neq 3,\\
				\frac{q^2-1}{2} & \mbox{ if } p = 3.
			\end{cases}
		\end{align*}
	\end{prop}
	\begin{proof}
		 Note that $O_q$ is an orbit of $K_q$, and $|O_q| = |O_q^\psi| = |O_q^{\psi^2}| = \frac{q^2-1}{2}$. It is immediate that for any element $x\in G_q$ conjugate to $h$, we have $(x,x^{-1}) = (x,x^{2}) = (x^{-2},x^{-1})$ whenever $p=3$. Hence, we deduce that if $p=3$, then $|C_q| = \frac{q^2-1}{2}$. For the rest of the proof, we assume that $p>3$. If $(x,y) \in O_q\cap Q_q^\psi \neq \varnothing$, then on the one hand $(x,y) \in O_q$, so we have $y = x^{-1}$, and on the other hand $(x,y) \in O_q^\psi$, so we also have $y = x^2$. In other words, $x^2 = x^{-1}$, and thus $x^3 = 1$. As $x$ and $h$ are conjugate, we must have $h^3 = 1$ which can only happen when $p = 3$. Similarly, $O_q\cap  O_q^{\psi^2} \neq \varnothing$ only when $p = 3$. If $(x,y) \in O_q^\psi \cap O_q^{\psi^2} \neq \varnothing$, then on the one hand $y = x^2$ since $(x,y) \in O_q^\psi$. On the other hand, since $(x,y) = (x,x^2) \in O_q^{\psi^2}$, we also have $(x^2)^2 = x$, so $x^3 = 1$. Again, we deduce that $p = 3$. The rest of the proof follows immediately since $C_q$ is a disjoint union of $O_q$, $O_q^\psi$, and $O_q^{\psi^2}$.
	\end{proof}

	\begin{prop}
		The set $C_q$ is not inverse closed if and only if $q\equiv 3\pmod 4$.\label{prop:inverse-closed}
	\end{prop}
	\begin{proof}
		$(\Leftarrow)$ By contrapositive, assume that $C_q$ is inverse closed. Note that every element of $C_q$ is of the form $(x,x^{-1})$, $(x,x^2)$, or $(x^{-2},x^{-1})$ for some $x\in G_q$ conjugate to $h$. Since $(h,h^{-1})^{-1} = (h^{-1},h) \in C_q$, we note that $(h^{-1},h) \in O_q$. Hence, there exists $g\in G_q$ such that $ghg^{-1} = h^{-1}$. In $G_q$, such an element $g$ conjugating $h$ to its inverse must be an involution. As the normalizer $\operatorname{N}_{G_q}(\langle h \rangle)$ of $\langle h\rangle$ in $G_q$ is isomorphic to $\mathbb{F}_q\rtimes \mathbb{Z}_{\frac{q-1}{2}} \leqslant \agl{1}{q}$, we deduce that $\frac{q-1}{2}$ must be even, otherwise there would not be an involution in $\operatorname{N}_{G_q}(\langle h\rangle)$. In other words, $q\equiv 1 \pmod 4$, and so $q\not\equiv 3\pmod 4$.
		
		$(\Rightarrow)$ Assume that $C_q$ is not inverse closed. Again, we use the fact that the elements of $C_q$ must be of the form $(x,x^{-1}), (x,x^2)$, or $(x^{-2},x^{-1})$ for some $x \in G_q$ conjugate to $h$. Suppose that $q\not\equiv 3 \pmod 4$. Then, $q\equiv 1 \pmod 4$ since $q$ is odd. As consequence, the normalizer $\operatorname{N}_{G_q}(\langle x\rangle)$ of $\langle x\rangle$ in $G_q$ contains an involution, which must conjugate $x$ to $x^{-1}$. Therefore, $(x,x^{-1})^{-1}$ also belongs to $C_q$, which in turns implies that $(x,x^2)^{-1}$ and $(x^{-2},x^{-1})^{-1}$ belong to $C_q$. Hence, $C_q$ is inverse closed. Therefore, we obtain a contradiction, so $q\equiv 3\pmod 4$.
	\end{proof}	
	
	Define the Cayley digraph $\Gamma_q = \operatorname{Cay}(G_q\times G_q,C_q)$ for any power $q$ of an odd prime. Our first goal is to show that $\Gamma_q$ is an arc-transitive digraph. To prove this, it is enough to show that there is a subgroup of $\Aut(\Gamma_q)$ which fixes $(1,1) \in G_q\times G_q$ and is transitive on $C_q$; see \cite[Theorem~3.2.8]{dobson2022symmetry}. 
		
	\begin{prop}
		The group $K_q\times \langle \psi \rangle$ is a subgroup of $ \Aut(\Gamma_q)$ fixing the element $(1,1)\in G_q\times G_q$.
	\end{prop}
	\begin{proof}
		We have $(g_1,h_1) \to (g_2,h_2)$ in $\Gamma_q$ if and only if $(g_2,h_2)(g_1,h_1)^{-1} = (g_2g_1^{-1},h_2h_1^{-1}) \in C_q$, which is equivalent to 
		\begin{align*}
			\mbox{$h_2h_1^{-1} = g_1g_2^{-1}$, $g_2g_1^{-1} = (h_2h_1^{-1})^2$, or $h_2h_1^{-1} = (g_2g_1^{-1})^2$.}
		\end{align*} 
		Now, for $x\in G_q$ and $1\leqslant i\leqslant 2$, we have
		\begin{align*}
			\gamma_x \psi^i(g_1,h_1) \to \gamma_x \psi^i (g_2,h_2) &\Leftrightarrow (xh_1^{-1}x^{-1},xh_1^{-1}g_1 x^{-1}) \to (xh_2^{-1}x^{-1},xh_2^{-1}g_2 x^{-1})\\
			& \Leftrightarrow \left((xh_2^{-1}x^{-1})(xh_1^{-1}x^{-1})^{-1},(xh_2^{-1}g_2 x^{-1})(xh_1^{-1}g_1 x^{-1})^{-1}\right) \in C_q\\
			& \Leftrightarrow \left(xh_2^{-1}h_1x^{-1},xh_2^{-1}g_2g_1^{-1}h_1 x^{-1}\right) \in C_q.
		\end{align*}
		Note that $\left(xh_2^{-1}h_1x^{-1},xh_2^{-1}g_2g_1^{-1}h_1 x^{-1}\right) \in C_q$ if and only if one of the following occurs: 
		\begin{enumerate}[(a)]
			\item $xh_2^{-1}g_2g_1^{-1}h_1 x^{-1} = (xh_2^{-1}h_1x^{-1})^{-1} = xh_1^{-1}h_2 x^{-1}$,
			\item $xh_2^{-1}h_1x^{-1} = (xh_2^{-1}g_2g_1^{-1}h_1 x^{-1})^2 = xh_2^{-1}g_2g_1^{-1}h_1 h_2^{-1}g_2g_1^{-1}h_1 x^{-1}$, or
			\item $xh_2^{-1}g_2g_1^{-1}h_1 x^{-1} = (xh_2^{-1}h_1x^{-1})^2 = xh_2^{-1}h_1h_2^{-1}h_1x^{-1}$.
		\end{enumerate}
		
		If (a) occurs, then $h_2^{-1}g_2g_1^{-1}h_1 = h_1^{-1}h_2$. Hence, we have $g_2g_1^{-1} = (h_2h_1^{-1})^2$. For (b), we have $h_2^{-1}h_1 = h_2^{-1}g_2g_1^{-1}h_1h_2^{-1}g_2g_1^{-1}h_1$, implying that $h_1h_2^{-1} = g_1g_2^{-1}g_1g_2^{-1} = (g_1g_2^{-1})^2$ or equivalently $h_2h_1^{-1} = (g_2g_1^{-1})^2$. Finally, for (c), we have $h_2^{-1}g_2g_1^{-1}h_1 = h_2^{-1}h_1h_2^{-1}h_1$, thus implying $g_1g_2^{-1} = h_2h_1^{-1}$. This proves that $\left(xh_2^{-1}h_1x^{-1},xh_2^{-1}g_2g_1^{-1}h_1 x^{-1}\right) \in C_q$ if and only if $(g_2g_1^{-1},h_2h_1^{-1}) \in C_q$. Consequently, $K_q \times \langle \psi \rangle$ acts an automorphism of $\Gamma_q$.
		It is immediate that $K_q\times \langle \psi \rangle$ acts faithfully on $G_q\times G_q$, so we deduce that it is a subgroup of $\Aut(\Gamma_q)$. It is clear that $K_q\times \langle \psi\rangle$ fixes $(1,1) \in G_q\times G_q$.
	\end{proof}

	\begin{cor}
		The graph $\Gamma_q$ is an arc-transitive digraph.\label{cor:arc-transitive}
	\end{cor}
	\begin{proof}
		It is enough to show that the stabilizer of $(1,1) \in G_q\times G_q$ in $\Aut(\Gamma_q)$ is transitive on $C_q$. It is clear that $K_q$ is transitive on $O_q$, $O_q^\psi$, and $O_q^{\psi^2}$. Since $(h,h^{-1})\in O_q$, $(h,h^2)\in O_q^\psi$, and $(h^{-2},h^{-1})\in O_q^{\psi^2}$ are in the same orbits of $\langle\psi\rangle$, we deduce that $K_q\times \langle \psi\rangle \leqslant \Aut(\Gamma_q)$ is transitive on $C_q$.
	\end{proof}
	
	Next, we show that $\Gamma_q$ is a vertex-primitive digraph. To do this, it is enough to find a primitive subgroup of $\Aut(\Gamma_q)$. We define the group $T = G_q\times G_q\times G_q$, and we consider the following action of $T$ on $G_q\times G_q$ defined on the generators as follows. For $x,y,z \in G_q$ and $(g,h)\in G_q \times G_q$, we let
	\begin{align*}
		(g,h)^{(x,1,1)} &:= (gx,h)\\
		(g,h)^{(1,y,1)}&:= (g,hy)\\
		(g,h)^{(1,1,z)} &:= (z^{-1}g,z^{-1}h).
	\end{align*} 
	The above definition yields an action of $T$ on $G_q\times G_q$.
	.
	\begin{prop}
		We have $T\leqslant \Aut(\Gamma_q)$.
	\end{prop}
	\begin{proof}
		Recall that $(g_1,h_1) \to (g_2,h_2)$ in $\Gamma_q$ if and only if $h_2h_1^{-1} = g_1g_2^{-1}$, $g_2g_1^{-1} = (h_2h_1^{-1})^2$, or $h_2h_1^{-1} = (g_2g_1^{-1})^2$. Now, for $(x,y,z)\in T$, there is an arc from $(g_1,h_1)^{(x,y,z)} = (z^{-1}g_1x,z^{-1}h_1y)$ to $(g_2,h_2)^{(x,y,z)} = (z^{-1}g_2x,z^{-1}h_2y)$ if and only if  one of the following is satisfied:
		\begin{itemize}
			\item $(z^{-1}h_2y)(z^{-1}h_1y)^{-1} = (z^{-1}g_1x)(z^{-1}g_2x)^{-1} \Leftrightarrow h_2h_1^{-1} = g_1g_2^{-1}$,
			\item $(z^{-1}g_2x)(z^{-1}g_1x)^{-1} = ((z^{-1}h_2y)(z^{-1}h_1y)^{-1})^2 \Leftrightarrow g_2g_1^{-1} = (h_2h_1^{-1})^2$,
			\item $(z^{-1}h_2y)(z^{-1}h_1y)^{-1} = ((z^{-1}g_2x)(z^{-1}g_1x)^{-1})^2 \Leftrightarrow h_2h_1^{-1} = (g_2g_1^{-1})^2$.
		\end{itemize}
		Therefore, we deduce that $(x,y,z)\in \Aut(\Gamma_q)$.
		
		The action is also faithful since if $(x,y,z)\in T$ such that $(g,h)^{(x,y,z)} = (g,h)$ for all $g,h\in G_q$, then it is clear that $(z^{-1}gx,z^{-1}hy) = (g,h)$ for all $g,h\in G_q$. Therefore, $x= y =z$ and $(x^{-1}gx,x^{-1}hx) = (g,h)$ for all $g,h\in G_q$. Hence, $x \in Z(G_q)$, which is the centre of $G_q$. So, we must have $x = 1 = y = z$. 
		We deduce that $T\leqslant \Aut(\Gamma_q)$. This completes the proof.
	\end{proof}

	Noting that 
	\begin{align}
		\psi^{-1}(x,y,z) \psi = (z,x,y)\label{eq:3-shift}
	\end{align}
	for any $(x,y,z)\in T$, we deduce that $\langle \psi\rangle$ normalizes $T$. Since $\psi \not \in T$ has order $3$, we have $\langle T,\psi\rangle =  T\rtimes \langle \psi\rangle$. 
	
	\begin{prop}
		$T\rtimes \langle \psi\rangle\leqslant \sym{G_q\times G_q}$ is a primitive group for any power $q$ of an odd prime.
	\end{prop}
	\begin{proof}
		Using \eqref{eq:3-shift} it is clear that $\langle\psi\rangle$ acts primitively by conjugation on the three canonical copies of $G_q$. By \cite[Theorem~4.5A]{dixon1996permutation}, the group $T\rtimes \langle \psi\rangle$ is a primitive group of diagonal type.
%
	\end{proof}
	\begin{cor}
		The digraph $\Gamma_q$ is a vertex-primitive digraph for any power $q>3$ of an odd prime.\label{cor:vertex-primitive}
	\end{cor}
		
	\section{Proof of Theorem~\ref{thm:main}}\label{sect:proof}
	
	\begin{table}[bt]
		\small\centering
		\begin{tabularx}{0.55\textwidth}{p{1cm} c c  c}
			\toprule
			$q$ & $\gcd(m_q(t),m^\prime_q(t))$ & $\operatorname{rank}(B_q)$ & $\operatorname{rank}(B_q^2)$ \\
			\midrule
			$7$ & $t$ & $42$  & $35$  \\
			$11$ & $t$ & $110$ & $99$ \\
			$19$ & $t$ & $342$ & $323$ \\
			$23$ & $t$ & $462$ & $439$ \\
			$27$ & $t$ & $702$ & $675$ \\
			$31$ & $t$ & $932$ & $899$ \\
			$43$ & $t$ & $1806$ & $1763$ \\
			$47$ & $t$ & $2162$ & $2115$ \\
			$59$ & $t^m,\ m\geqslant 1$ & $3424$ & $3363$ \\
			$67$ & $t^m,\ m\geqslant 1$ & $4430$ & $4355$ \\
			$71$ & $t^m,\ m\geqslant 1$ & $5002$ & $4899$ \\
			$79$ & $t^m,\ m\geqslant 1$ & $6162$ & $6085$ \\
			$83$ & $t^m,\ m\geqslant 1$ & $6806$ & $6723$ \\
			\bottomrule
		\end{tabularx}
		\caption{The rank and minimal polynomial of the eigenvalue $0$ of $B_q$.}\label{tab}
	\end{table}
	
	For $q \equiv 3\pmod 4$, Proposition~\ref{prop:inverse-closed}, Corollary~\ref{cor:arc-transitive}, and Corollary~\ref{cor:vertex-primitive} show that $\Gamma_q$ is a vertex-primitive arc-transitive non-symmetric digraph. It remains to show that it is non-diagonalizable.
	
	\subsection{Reduction to the permutation representation}
	The adjacency matrix $A$ of $\Gamma_q$ has $|\psl{2}{q}|^2$ rows and columns, so we will find a smaller non-diagonalizable matrix instead.
	Let $\rho: G_q\times G_q \to \operatorname{GL}_{|G_q|^2}(\mathbb{C})$ be the right-regular representation of $G_q\times G_q$ as matrices. Then, it is clear that the adjacency matrix of $\Gamma_q$ is
	\begin{align*}
		A = \rho(C_q) =  \sum_{g\in C_q} \rho(g).
	\end{align*}
	If $\operatorname{Irr}(G_q\times G_q) = \{ \pi_0,\pi_1,\ldots,\pi_\ell \}$ is a complete list of non-equivalent irreducible representations of $G_q\times G_q$ over $\mathbb{C}$, then the matrix $A$ is similar to the block diagonal matrix
	\begin{align*}
		d_0\pi_0(C_q) \oplus d_1 \pi(C_q)\oplus \ldots \oplus d_\ell \pi_\ell(C_q),
	\end{align*}
	where $d_i = \operatorname{tr}(\pi_i(I))$ and $d_i\pi(C_q) = \underbrace{\pi_i(C_q)\oplus \ldots \oplus \pi_i(C_q)}_{d_i}$, for $0\leqslant i\leqslant \ell$. See \cite[Proposition~7.1]{krebs2011expander}. Therefore, $A$ is non-diagonalizable if and only there exists $0\leqslant i\leqslant \ell$ such that $\pi_i(C_q)$ is non-diagonalizable.
	
	To find a smaller non-diagonalizable matrix, we turn our attention to the permutation character of the natural permutation representation of $G_q$. The group $G_q$ acts doubly transitively on the projective line $\pg{1}{q}$, so its permutation representation, denoted from hereon by $\Phi$, is the sum of two irreducible representations, one of which has dimension $q$. The matrix $\Phi(g)$ is the matrix representation in $\operatorname{Mat}_{\pg{1}{q}}(\mathbb{C})$ of the permutation $g$ of the set $\pg{1}{q}$. Assume that $\rho_0$ is the trivial representation and $\rho_1$ is the other irreducible representation of dimension $q$ in the permutation representation of $G_q$. Then, $\Phi = \rho_0\oplus q\rho_1$, and  
	\begin{align*}
		(\Phi \otimes &\Phi) (C_q)\\ 
		&=\\ 
		\sum_{(g,h) \in C_q} ((\rho_0\otimes \rho_0) (g,h) \oplus q (\rho_0\otimes \rho_1)(g,h)&\oplus q(\rho_1\otimes \rho_0)(g,h)\oplus q^2(\rho_1\otimes \rho_1)(g,h)).
	\end{align*}
	
	Since $\rho_i \otimes \rho_j \in \operatorname{Irr}(G_q\times G_q)$ for $0\leqslant i,j\leqslant 1$, we deduce that if $(\Phi \otimes \Phi)(C_q)$ is not diagonalizable, then so is $A = \rho(C_q)$. We use this fact for the rest of the proof.
	
	Let $B_q:=(\Phi\otimes \Phi)(C_q)$, and denote the minimal polynomial of the matrix $B_q$ by $m_q(t)$.
	Then, $B_q$ is diagonalizable if and only if $\gcd(m_q(t),m^\prime_q(t)) = 1$. If $B_q$ is diagonalizable, then for any eigenvalue $\lambda$ of $B_q$, we have
	\begin{align*}
		\operatorname{rank}(B_q-\lambda I) = \operatorname{rank}((B_q-\lambda I)^2).
	\end{align*}
	Therefore, if $\operatorname{rank}(B_q-\lambda I) > \operatorname{rank}((B_q-\lambda I)^2)$, then $B_q$ is also non-diagonalizable. In particular, recall in fact that $\operatorname{rank}(B_q-\lambda I) - \operatorname{rank}((B_q-\lambda I)^2)$ is the number of Jordan block of the eigenvalue $\lambda$ of size at least $2$. 
	
	\subsection{Computational proof}
	The rest of the proof is computational in nature, and the computer algebra system  \verb*|SageMath| \cite{sagemath} is our main tool. A supplementary \verb*|SageMath| code reproducing the computations is also provided in \cite{Sarobidy2026}. The computations were performed in 3591 seconds on a 3.400GHz Intel i5-8250U processor and 24 GB of RAM. 
	
	For the remainder of this section, we let $7\leqslant q\leqslant 100$ such that $q\equiv 3\pmod 4$. The following computational lemmas can be directly verified with the \verb*|SageMath| code.
	
	\begin{clem}
		The number $0$ is an eigenvalue of the matrix $B_q$. In particular, the digraph $\Gamma_q$ is singular.\label{clem1}
	\end{clem} 
	
	Using the above fact, we determine $\operatorname{rank}(B_q)$ and $\operatorname{rank}(B_q^2)$. The following result holds.
	\begin{clem}
		We have $\operatorname{rank}(B_q)- \operatorname{rank}(B_q^2)\geq q$.\label{clem2}
	\end{clem}
	
	By the above lemma, we deduce that $B_q$ is not diagonalizable, and by extension, $\Gamma_q$ is also not diagonalizable. This completes the proof of Theorem~\ref{thm:main}. The values of $\gcd(m_q(t),m^\prime_q(t))$, $\operatorname{rank}(B_q)$, and $\operatorname{rank}(B_q^2)$ are given in Table~\ref{tab}.
		
	\section{Concluding remarks}
	
	In this paper, we showed in Theorem~\ref{thm:main} that there exists non-diagonal vertex-primitive arc-transitive digraphs, thus disproving a conjecture of Li et al. in \cite{zbMATH07829397}. Using digraph product, we have also extended the digraphs in Theorem~\ref{thm:main} to produce infinite families of non-diagonalizable vertex-primitive arc-transitive digraphs (see Corollary~\ref{cor:main}). A natural question is whether one can find a genuine infinite family of non-diagonalizable vertex-primitive arc-transitive digraphs which do not come from digraph products. Based on the results compiled in Table~\ref{tab}, we conjecture the following.
	\begin{conj}
		The digraph $\Gamma_q$ is non-diagonalizable for any odd prime power $q\equiv 3\pmod 4$.
	\end{conj}
	
	 The eigenspace where non-diagonalizability occurs is always that of the eigenvalue $0$ for all cases in Theorem~\ref{thm:main}. Therefore, it is natural to ask the following questions.
	\begin{qst}
		Provided that $\Gamma_q$ is non-diagonalizable, is $0$ an eigenvalue of $\Gamma_q$? If so, can we always detect non-diagonalizability from the eigenspace of $0$, and is $\operatorname{rank}(B_q)-\operatorname{rank}(B_q^2)\geq q$?
	\end{qst}
	
	\begin{rmk}
		When $q = 3$, the digraph $\Gamma_q$ is a non-diagonalizable arc-transitive Cayley digraph which is not primitive, since $\psl{2}{3} = \alt{4}$ is not simple. The author first came across the digraph $\Gamma_3$ while working on \cite{razafimahatratra2024note}. After revisiting Conjecture~\ref{conj} recently, we realized that the construction in $\Gamma_3$ can be extended more generally to the graph $\Gamma_5$ and the digraph $\Gamma_7$. The rest of the paper expands on these two digraphs.
	\end{rmk}
	
	\subsection*{Statements and Declarations}
	\subsubsection*{Funding}
	The author declares that no funds, grants, or other support were received during the preparation of this manuscript.
	
	\subsubsection*{Competing Interests} The author has no relevant financial or non-financial interests to disclose.
	
	\subsubsection*{Data availability} No datasets were used in the manuscript.
	
	\printbibliography
\end{document}